\documentclass[letterpaper, 10 pt, conference]{ieeeconf}

\IEEEoverridecommandlockouts

\usepackage{graphicx}
\usepackage{amsmath}
\usepackage{amssymb}
\usepackage{cite}
\usepackage{multirow}
\usepackage{tikz}
\usepackage{ulem}
\usepackage{booktabs}
\usetikzlibrary{patterns,decorations.pathmorphing,arrows.meta,calc}

\title{\LARGE \bf
Symbolic identification of high-dimensional nonlinear port-Hamiltonian systems on graphs
}

\author{Achraf El Messaoudi$^{1}$, Karim Cherifi$^{1}$, Yann Le Gorrec$^{1}$ and Yongxin Wu$^{1}$
\thanks{This work has been supported by the EIPHI Graduate School (contract ANR-17-EURE-0002) and by the Bourgogne-Franche-Comt\'e Region. Computations have been performed on the supercomputer facilities of the M\'esocentre de calcul de Franche-Comt\'e.}
\thanks{$^{1}$Universit\'e Marie et Louis Pasteur, SUPMICROTECH, CNRS, institut FEMTO-ST, F-25000 Besan\c{c}on, France}
}

\begin{document}

\maketitle
\thispagestyle{empty}
\pagestyle{empty}

\begin{abstract}

This paper introduces an extension of PH-Symb to high-dimensional nonlinear port-Hamiltonian (pH) systems arising from the spatial discretization of distributed-parameter systems, aiming to construct explicit pH models on graphs. Each node and edge of the graph is described by a Kolmogorov--Arnold network (KAN). The pH structure is enforced by construction, and each network admits a symbolic interpretation. The proposed method is illustrated on a two-dimensional grid of nonlinear mass-spring-damper systems, representing a finite-dimensional approximation of a distributed-parameter mechanical system. We show that, when nodes and edges of the same orientation share the same parameters and the input locations are known, a model learned on a small graph extends to larger graphs without retraining, and that a short calibration of the coefficients suffices when the parameters differ but the nonlinearities are the same.

\end{abstract}

%%%%%%%%%%%%%%%%%%%%%%%%%%%%%%%%%%%%%%%%%%%%%%%%%%%%%%%%%%%%%%%%%%%%%%%%%%%%%%%%
\section{INTRODUCTION}

Building models of nonlinear dynamical systems from measured data is a central problem in systems and control \cite{ljung1999,schoukens2019}. Machine learning methods make it possible to identify nonlinear models from input-state or input-output data \cite{pillonetto2025}; however, the resulting black-box models lack physical interpretability. The port-Hamiltonian (pH) framework is of particular interest in this context. It describes the energy exchanges within a system through its power-conserving interconnection, dissipation, stored energy and power-conjugate ports \cite{maschke1992,vanderschaft2014,vanderschaft2017}, and supports passivity-based control \cite{ortega2002}.

Existing structure-preserving approaches to pH learning rely on neural networks \cite{desai2021,eidnes2023,cherifi2025,moradi2026,linares2026oscillation} or kernel-based methods \cite{beckers2022, shali2026, ewering2026}, which generally hide the pH components inside black-box functions. PH-Symb \cite{elmessaoudi2026phsymb} combines Kolmogorov--Arnold networks (KANs) \cite{liu2024kan,elmessaoudi2026phkan} and sparse regression \cite{brunton2016} to give explicit symbolic expressions of all the pH components, while enforcing the pH structure by construction. However, these approaches mostly consider low-dimensional systems.

Distributed-parameter systems are in practice discretized in space, which leads to high-dimensional pH models \cite{ponce2024,diaz2026}. Learning them directly with MLPs would be expensive, since the number of parameters grows with the dimension. This cost can be reduced by adding prior knowledge, which greatly improves the accuracy and the training efficiency of the learned models \cite{cherifi2025}. This idea has been applied to distributed-parameter systems with Gaussian processes, which learn the Hamiltonian for a known differential operator \cite{tan2024}. Pseudo-Hamiltonian neural networks \cite{eidnes2023pde} and port-Hamiltonian neural networks for a nonlinear string \cite{linares2026string} use convolutions that apply the same small network at every point of the grid. However, these approaches have been demonstrated only on one-dimensional domains, and their nonlinear terms remain neural networks without explicit expression.

To address these limitations, the main contribution of this paper is an extension of PH-Symb to systems described by graphs \cite{vanderschaft2013graphs}. To our knowledge, it is the first nonlinear system identification method on graphs that preserves the port-Hamiltonian structure. The method builds the graph's incidence structure into the model. This is the same structure that arises when pH PDEs are discretized on simplicial complexes \cite{seslija2012}. The constitutive relations are learned by local KANs shared by all nodes and edges of the same type, which yields symbolic pH models that are independent of the size of the graph. As a consequence, a model learned on a small graph extends to larger ones without retraining when the local laws are the same, and with only a short calibration when the nonlinearities are the same but their coefficients differ. We illustrate these properties on a regular grid of masses and springs, which corresponds to the finite difference scheme of the two-dimensional wave equation \cite[Section 11.5]{2DWavebook_2009}. The springs and dampers are nonlinear, and a model learned on $3\times3$ masses is extended up to $10\times10$.

\begin{figure*}[t]
\centering
\resizebox{\textwidth}{!}{\input{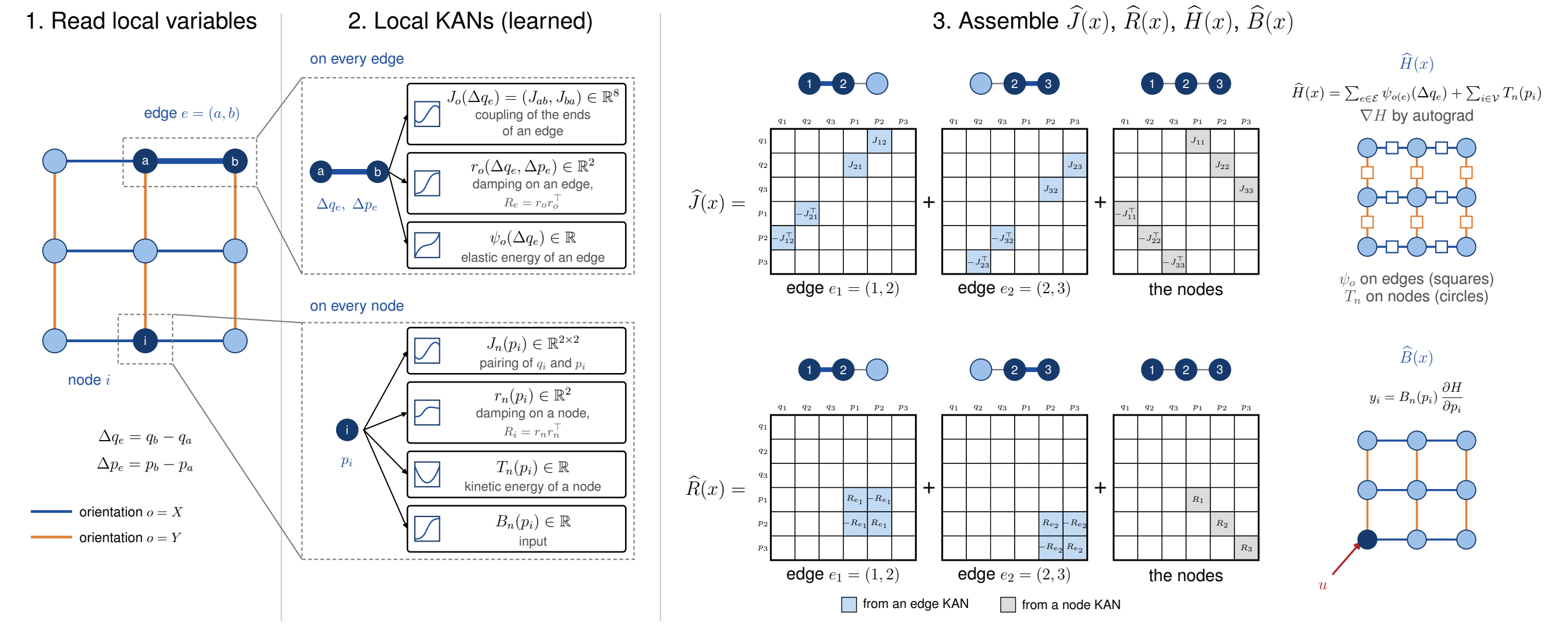}}
\caption{Local KANs on the graph. 1) Local variables of each edge and node. 2) Local functions, learned by KANs and shared by the edges of the same orientation and by all the nodes. 3) Assembly into $\widehat J$, $\widehat R$, $\widehat H$ and $\widehat B$, each cell standing for a $2\times2$ block.}
\label{fig:architecture}
\end{figure*}

The paper is organised as follows. Section~\ref{sec:problem} formulates the problem, Section~\ref{sec:method} presents the proposed method, and Section~\ref{sec:example} illustrates it on a numerical example. Section~\ref{sec:conclusion} concludes the paper.

\section{PROBLEM FORMULATION}\label{sec:problem}

\subsection{Port-Hamiltonian systems}

We consider finite-dimensional nonlinear pH systems \cite{maschke1992,vanderschaft2017} of the form
\begin{align}
\dot x &= \big(J(x)-R(x)\big)\nabla H(x) + B(x)\,u, \label{eq:dyn}\\
y &= B(x)^\top \nabla H(x), \label{eq:out}
\end{align}
where $x(t)\in\mathbb{R}^n$ is the state, $u(t)\in\mathbb{R}^m$ the input and $y(t)\in\mathbb{R}^m$ the output. The matrices $J(x)$ and $R(x)\in\mathbb{R}^{n\times n}$ are the interconnection and dissipation matrices, with $J(x)=-J(x)^\top$ and $R(x)=R(x)^\top\succeq 0$. The Hamiltonian $H:\mathbb{R}^n\to\mathbb{R}$ is the energy stored in the system and $\nabla H$ is its gradient with respect to $x$. The matrix $B(x)\in\mathbb{R}^{n\times m}$ is the input matrix. The input $u$ and the output $y$ are power-conjugate, and along the solutions
\begin{equation}
\dot H = -\nabla H(x)^\top R(x)\,\nabla H(x) + y^\top u \le y^\top u .\label{eq:balance}
\end{equation}
The rate of change of the stored energy is the supplied power $y^\top u$ minus the dissipated power $\nabla H(x)^\top R(x)\,\nabla H(x)$. In the following, the dependence on $x$ is omitted when it is clear from the context.

\subsection{Port-Hamiltonian systems on graphs}

The pH formulation on graphs \cite{vanderschaft2013graphs} applies to any pH system whose interconnection, energy storage, and dissipation can be associated with the nodes and the edges of a directed graph $\mathcal{G}=(\mathcal{V},\mathcal{E})$, where $\mathcal{V}$ is a finite set of nodes and $\mathcal{E}$ a finite set of directed edges. Each edge $e\in\mathcal{E}$ corresponds to an ordered pair $(a,b)$ of nodes, its tail $a$ and its head $b$ \cite[Section 2.1]{vanderschaft2013graphs}. We consider the graph formulation of the mass-spring-damper systems in \cite[Section 3.2]{vanderschaft2013graphs}, which matches the numerical example in Section~\ref{sec:example}. The nodes $i\in\mathcal{V}=\{1,\dots,n_v\}$ are the masses and the edges are the springs in parallel with the dampers. An edge end may be a fixed point, such as a wall, a massless boundary vertex at rest \cite[(17)]{vanderschaft2013graphs}.

Such graphs are the simplest case of the structures used in the spatial discretization of pH PDEs.  The framework of \cite{vanderschaft2013graphs} can be extended to $k$-complexes, which gives finite-dimensional pH models of distributed-parameter systems, as obtained with discrete exterior geometry on simplicial complexes \cite{seslija2012}. With finite differences on staggered grids, the Hamiltonian becomes a sum of local energy terms, in the generalized momenta and in the generalized coordinates, evaluated at the points of two interleaved grids \cite{diaz2026}. For nonlinear elasticity, the Hamiltonian is the integral of the kinetic energy and of a strain energy density \cite{ponce2026}. In the graph model, $T_n$ and $\psi_o$ play the role of these two energies.

The model is built from local variables and local functions (Fig.~\ref{fig:architecture}). Node $i$ has a position $q_i\in\mathbb{R}^2$, measured from its rest position, and a momentum $p_i\in\mathbb{R}^2$, so that $x=(q,p)\in\mathbb{R}^n$ with $n=4n_v$. Edge $e=(a,b)$ has the elongation of its spring \cite[Section 3.2.1]{vanderschaft2013graphs} and the relative momentum of the ends of its damper,
\begin{equation}
\Delta q_e=q_b-q_a,\qquad \Delta p_e=p_b-p_a, \label{eq:dq}
\end{equation}
a fixed point, such as a wall, does not move so its position measured from its rest position and its momentum are zero, $q=p=0$.

These variables (Fig.~\ref{fig:architecture}(1)) are the arguments of the local functions. Each edge has an orientation $o(e)\in\mathcal{O}=\{X,Y\}$, which is its horizontal ($X$) or vertical ($Y$) direction on the grid. The edges of an orientation share the same functions, as do all the nodes. These functions (Fig.~\ref{fig:architecture}(2)) describe the physics of the edges and of the nodes through the interconnection ($J_o$, $J_n$), the dissipation ($r_o$, $r_n$), the energy storage ($\psi_o$, $T_n$) and the input ($B_n$). Their assembly (Fig.~\ref{fig:architecture}(3)) gives the matrices $\widehat J$, $\widehat R$, $\widehat H$ and $\widehat B$ of the identified model, as opposed to $J$, $R$, $H$ and $B$ of the true system, as detailed below.

\begin{figure}[!htbp]
\centering
\resizebox{0.52\columnwidth}{!}{\input{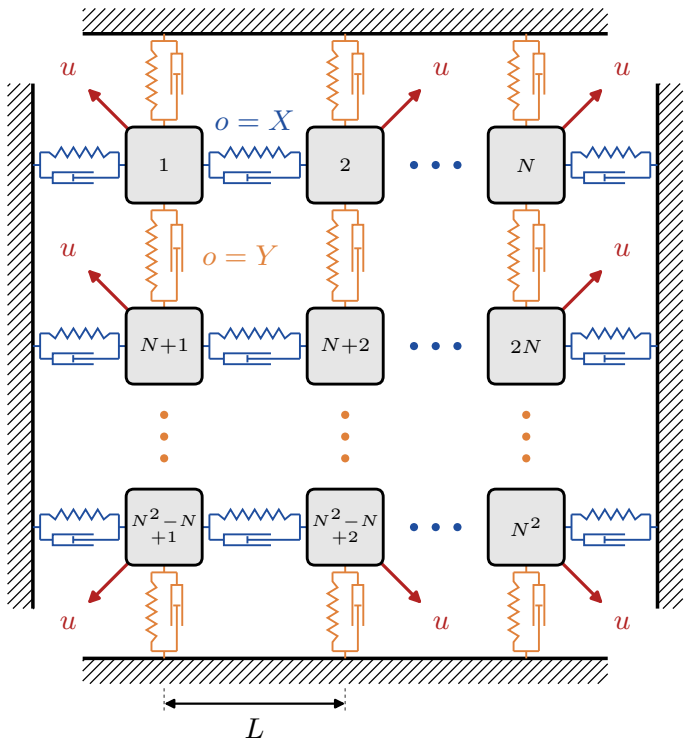}}
\caption{Grid of $N\times N$ masses, with $N=3,4,5,10$, anchored to walls and spaced by $L$. Each edge is a spring in parallel with a damper, the horizontal (blue) and vertical (orange) edges having the orientations $o=X$ and $o=Y$, respectively. The forces $u_i$ are applied to the border masses, whose velocities give the outputs $y_i$. The masses are numbered row by row from the top left.}
\label{fig:system}
\end{figure}

\begin{itemize}\setlength{\itemsep}{2pt}
\item \textbf{Interconnection.} The interconnection matrix $\widehat J$ has the form
\begin{equation}
\widehat J=\begin{bmatrix}0 & \widehat J_{qp}\\ -\widehat J_{qp}^\top & 0\end{bmatrix}, \label{eq:J}
\end{equation}
where $\widehat J_{qp}$ is a block matrix of $n_v\times n_v$ blocks $J_{ij}$ of size $2\times 2$. Each node $i$ gives the diagonal block $J_{ii}=J_n(p_i)$, and each edge $e=(a,b)$, which couples two neighbouring nodes, gives the two blocks
\begin{equation}
(J_{ab},J_{ba})=J_{o(e)}(\Delta q_e), \label{eq:W}
\end{equation}
the other blocks being zero (Fig.~\ref{fig:architecture}(3)).

\item \textbf{Dissipation.} The dissipation acts on the momenta only,
\begin{equation}
\widehat R=\begin{bmatrix}0 & 0\\ 0 & \widehat R_p\end{bmatrix}, \label{eq:Rfull}
\end{equation}
where $\widehat R_p$ is a block matrix of $n_v\times n_v$ blocks $R_{ij}$ of size $2\times 2$. Each node $i$ has $R_i=r_ir_i^\top$ with $r_i=r_n(p_i)$ and each edge $e$ has $R_e=r_er_e^\top$ with $r_e=r_{o(e)}(\Delta q_e,\Delta p_e)$, which makes $\widehat R$ positive semidefinite. Then
\begin{align}
R_{ii}&=R_i+\sum_{e\in\mathcal{E}_i}R_e, \nonumber\\
R_{ij}&=-\sum_{e\in\mathcal{E}_i\cap\mathcal{E}_j}R_e,\quad i\neq j, \label{eq:R}
\end{align}
where $\mathcal{E}_i\subset\mathcal{E}$ is the set of edges connected to node $i$.
An edge damper $R_e$ opposes the relative velocity of its two nodes, and applies the force $-R_e(v_b-v_a)$ to $b$ and the opposite force to $a$, with $v_i$ the velocity of node $i$ in (\ref{eq:grad}) \cite[(20)]{vanderschaft2013graphs}. It therefore adds $R_e$ at $(a,a)$ and $(b,b)$ and $-R_e$ at $(a,b)$ and $(b,a)$ (Fig.~\ref{fig:architecture}(3)). A node damper $R_i$ opposes the absolute velocity of node $i$, like a damper connecting it to the ground, and only adds $R_i$ at $(i,i)$.

\item \textbf{Energy.} The Hamiltonian is the energy stored in the springs and the masses, namely the sum of the elastic energy $\psi_{o(e)}$ of the edges and the kinetic energy $T_n$ of the nodes (Fig.~\ref{fig:architecture}(2)),
\begin{equation}
\widehat H(x)=\sum_{e\in\mathcal{E}}\psi_{o(e)}(\Delta q_e)+\sum_{i\in\mathcal{V}}T_n(p_i), \label{eq:H}
\end{equation}
and its gradient gives the velocities $v_i$ and, with the elastic force $f_e$ of edge $e$, the force on node $i$,
\begin{gather}
v_i=\frac{\partial \widehat H}{\partial p_i},\quad f_e=\nabla\psi_{o(e)}(\Delta q_e), \nonumber\\
\frac{\partial \widehat H}{\partial q_i}=\sum_{e\in\mathcal{E}_i^{+}}f_e-\sum_{e\in\mathcal{E}_i^{-}}f_e, \label{eq:grad}
\end{gather}
where $\mathcal{E}_i^{+}=\{(a,b)\in\mathcal{E}: i=a\}$ and $\mathcal{E}_i^{-}=\{(a,b)\in\mathcal{E}: i=b\}$ are the edges entering and leaving node $i$, so that $\mathcal{E}_i=\mathcal{E}_i^{+}\cup\mathcal{E}_i^{-}$.

\item \textbf{Input.} A force $u_i\in\mathbb{R}^2$ is applied to each node $i$ of the set $\mathcal{U}$ of actuated nodes, the border masses in Fig.~\ref{fig:system} \cite[(16)]{vanderschaft2013graphs}. The input acts on the momenta of the nodes of $\mathcal{U}$ through the block matrix $\widehat B_p$ with $2\times 2$ blocks
\[
[\widehat B_p]_{ik}=\begin{cases}B_n(p_i)\,I_2 & \text{if $i$ is the $k$-th node of $\mathcal{U}$,}\\ 0 & \text{otherwise,}\end{cases}
\]
and the input matrix is
\begin{equation}
\widehat B=\begin{bmatrix}0\\ \widehat B_p\end{bmatrix}, \label{eq:input}
\end{equation}
so that $u_i$ acts on the momentum of node $i$ through $B_n(p_i)$ and the output is $y_i=B_n(p_i)\,v_i$, $i\in\mathcal{U}$. Each actuated node has its own input, but the inputs may be correlated when the load is distributed over the boundary or the domain, as for a pressure on a plate or a force profile along an edge. Our model does not require them to be independent, since $\widehat B$ acts node by node.
\end{itemize}

In summary, the graph, with its orientations, its fixed points and $\mathcal{U}$, is known, and the functions of Fig.~\ref{fig:architecture}(2) are unknown, $J_n$ and $B_n$ being taken constant in this paper as a prior.

\textit{Remark 1:} We consider that the local functions are shared by all the nodes and by all the edges of the same orientation. The number of unknowns depends on the number of types of nodes and edges, not on the size of the graph. A model learned on a small graph can thus be extended to larger ones, directly if the larger graph has the same local laws, or after a short calibration if its parameters differ while the nonlinearities are the same.

\subsection{Identification problem}

We consider input-state-output (ISO) data $\mathcal{D}=\{(x_k^{(r)},u_k^{(r)},y_k^{(r)})\}$ collected on a graph, where $k$ is the time sample of experiment $r=1,\dots,N_e$. The problem consists in
\begin{enumerate}
\item[(i)] identifying symbolic expressions of the unknown functions such that the model of Section~II-B predicts the state and output trajectories,
\item[(ii)] predicting without retraining the dynamics of a larger graph, whose topology and actuated nodes are given and whose nodes and edges follow the same local laws, and
\item[(iii)] adapting the model by a short calibration when the parameters differ across the graph but the nonlinearities are the same.
\end{enumerate}

\section{PROPOSED METHOD}\label{sec:method}

\subsection{PH-Symb on graphs}

As in PH-Symb \cite{elmessaoudi2026phsymb}, each unknown function $f\in\{J_o,J_n,r_o,r_n,\psi_o,T_n,B_n\}$ of Fig.~\ref{fig:architecture}(2) is represented by a KAN $\Phi_f$ (Section~\ref{sec:kan}), with
\begin{gather}
\Phi_{J_o}:\mathbb{R}^2\to\mathbb{R}^8,\quad \Phi_{J_n}:\mathbb{R}^2\to\mathbb{R}^4,\nonumber\\
\Phi_{r_o}:\mathbb{R}^4\to\mathbb{R}^2,\quad \Phi_{r_n}:\mathbb{R}^2\to\mathbb{R}^2,\nonumber\\
\Phi_{\psi_o},\Phi_{T_n},\Phi_{B_n}:\mathbb{R}^2\to\mathbb{R},
\end{gather}
the outputs of $\Phi_{J_o}$ and $\Phi_{J_n}$ being arranged into $(J_{ab},J_{ba})$ and $J_n$. These functions are assembled on the graph into $\widehat J$, $\widehat R$, $\widehat H$ and $\widehat B$ by (\ref{eq:J})--(\ref{eq:input}), and the identified model is
\begin{align}
\dot{\widehat x}&=\big(\widehat J(x)-\widehat R(x)\big)\nabla\widehat H(x)+\widehat B(x)\,u, \nonumber\\
\widehat y&=\widehat B(x)^\top\nabla\widehat H(x). \label{eq:model}
\end{align}
Symbolic regression is then applied to each spline edge function of the KANs to obtain an explicit expression from a prescribed library.

\subsection{KAN blocks}\label{sec:kan}

A KAN \cite{liu2024kan} is a network where each edge carries a trainable univariate function, represented by a spline, and each node sums the outputs of its incoming edge functions \cite[Section 3.1]{elmessaoudi2026phsymb}. For a local function $f$, the KAN block is the composition
\begin{equation}
\Phi_f=\Phi_{L_f}\circ\cdots\circ\Phi_1, \label{eq:block}
\end{equation}
where $L_f$ is the number of layers. Let $h=[h_1,\dots,h_{d_{\ell-1}}]^\top$ be the input of layer $\Phi_\ell$. The value returned by the $j$th node of $\Phi_\ell$ is
\begin{equation}
[\Phi_\ell(h)]_j=\sum_{i=1}^{d_{\ell-1}}\phi^f_{\ell,j,i}(h_i),\qquad j=1,\dots,d_\ell, \label{eq:layer}
\end{equation}
where $\phi^f_{\ell,j,i}:\mathbb{R}\to\mathbb{R}$ is the trainable spline on the edge from the input node $i$ to the output node $j$. Thus $\phi^f_{\ell,j,i}$ denotes one edge function, $\Phi_\ell$ one layer and $\Phi_f$ the complete block, whose output is the vector $[\Phi_{f,1}\cdots\Phi_{f,d_{\mathrm{out}}}]^\top$ of the $d_{\mathrm{out}}$ output nodes.

\subsection{Symbolic regression}

The edge functions of a KAN can be inspected individually, which makes it more interpretable than a multilayer perceptron. However, they are represented by splines and are not symbolic by construction. Following SINDy-KAN \cite{howard2026}, PH-Symb applies sparse regression to each KAN edge during training \cite[Section 3.3]{elmessaoudi2026phsymb}. Consider an edge $\phi^f_{\ell,j,i}$ and let $x\in\mathbb{R}$ denote its scalar input, distinct from the state. The spline is approximated by a linear combination of candidate functions $\theta_1,\dots,\theta_{n_\Theta}$,
\begin{equation}
\phi^{f,\Xi}_{\ell,j,i}(x)=\theta(x)^\top\xi^f_{\ell,j,i}=\sum_{q=1}^{n_\Theta}\xi^f_{\ell,j,i,q}\,\theta_q(x), \label{eq:xi}
\end{equation}
where $\theta(x)=[\theta_1(x)\cdots\theta_{n_\Theta}(x)]^\top$ contains the candidate functions and $\xi^f_{\ell,j,i}\in\mathbb{R}^{n_\Theta}$ their coefficients. The matrix $\Xi$ collects the coefficient vectors row-wise over all the KAN edges. Over a minibatch of $N_b$ samples, the candidate functions and the spline are evaluated at the $N_b$ inputs of the edge and collected in $\Theta\in\mathbb{R}^{N_b\times n_\Theta}$ and $\varphi\in\mathbb{R}^{N_b}$, and the coefficients are obtained by ridge regression
\begin{equation}
\xi^f_{\ell,j,i}=\arg\min_{c\in\mathbb{R}^{n_\Theta}}\ \|\varphi-\Theta c\|_2^2+\gamma\|c\|_2^2,\qquad \gamma>0, \label{eq:ridge}
\end{equation}
which is recomputed as the splines and the minibatch change during training. The matrix $\Xi$ is generally not sparse. A trainable matrix $\Lambda$ of the same size is therefore introduced to obtain sparse symbolic expressions: for each edge, its row $\lambda^f_{\ell,j,i}\in\mathbb{R}^{n_\Theta}$ defines
\begin{equation}
\phi^{f,\Lambda}_{\ell,j,i}(x)=\theta(x)^\top\lambda^f_{\ell,j,i}. \label{eq:lambda}
\end{equation}
The training of $\Lambda$ and its coupling with $\Xi$ are described in Section~III-D. After training, the retained edge expressions are composed through the layers of each block and assembled on the graph by (\ref{eq:J})--(\ref{eq:input}), which gives the symbolic expressions of $\widehat J$, $\widehat R$, $\widehat H$ and $\widehat B$.

\subsection{Training}\label{subsec: Training}

The input-state-output data $\mathcal{D}$ (Section~II-C) are normalized with the structure-preserving transformation of \cite[Theorem 1]{elmessaoudi2026phsymb}, where $D=\mathrm{diag}(d_qI,d_pI)$ has one scale $d_q$ for all the positions and one scale $d_p$ for all the momenta. For $\nu\in\{\mathrm{KAN},\Xi,\Lambda\}$, the data loss on a minibatch $\mathcal{B}$ is
\begin{equation}\begin{split}
\mathcal{L}_\nu&=\frac{\lambda_x}{n|\mathcal{B}|}\sum_{k\in\mathcal{B}}\big\|\widehat f_\nu(x_k,u_k)-\zeta_k\big\|_2^2\\
&\quad+\frac{\lambda_y}{m|\mathcal{B}|}\sum_{k\in\mathcal{B}}\big\|\widehat y_\nu(x_k)-y_k\big\|_2^2, \end{split}\label{eq:loss}
\end{equation}
where $\widehat f_\nu$ and $\widehat y_\nu$ are the right-hand sides of (\ref{eq:model}) with the splines ($\nu=\mathrm{KAN}$), the coefficients $\Xi$ or the coefficients $\Lambda$, and $\zeta_k\simeq\dot x_k$ are the state derivatives estimated by the Savitzky--Golay filter\cite{savitzky1964}. The outputs $y_i$ are available at the actuated nodes only. The total objective is given by
\begin{equation}
\mathcal{L}=\sum_{\nu}\omega_\nu\mathcal{L}_\nu+\alpha_2\|\Lambda-\Xi\|_F^2+\alpha_1\|\Lambda\|_1, \label{eq:objective}
\end{equation}
with $\omega_\nu,\alpha_1,\alpha_2\ge 0$ as in \cite[(21)--(23)]{elmessaoudi2026phsymb}. The splines, $\Xi$ and $\Lambda$ are trained together by minimizing (\ref{eq:objective}). Then $\Lambda$ alone is refined with the splines frozen, by minimizing $\mathcal{L}_\Lambda$. The resulting coefficients in $\Lambda$ represent the symbolic model.

\begin{figure*}[!t]
\centering
\includegraphics[width=\textwidth]{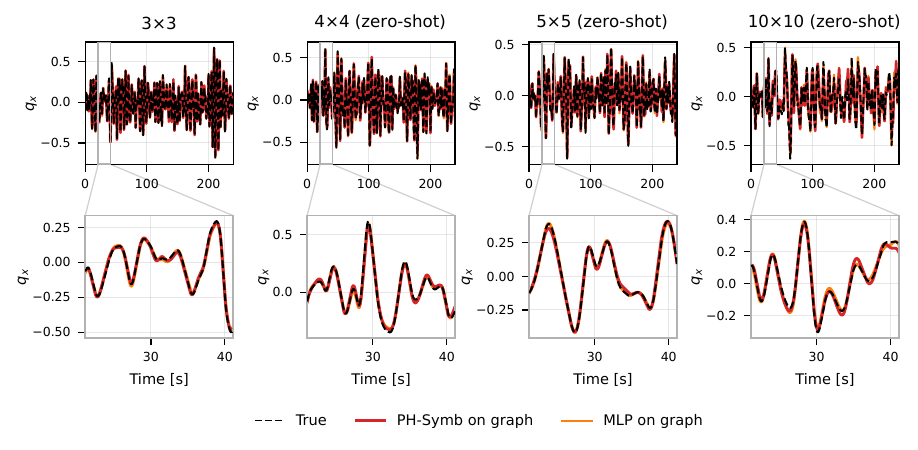}
\caption{Simulated and true displacement $q_x$ of the central mass (Fig.~\ref{fig:system}), which is mass 5, 10, 13 and 55 for $N=3,4,5,10$ for a test experiment (top), and zoom on 20~s (bottom). The model trained on the $3\times3$ grid is used on the $4\times4$, $5\times5$ and $10\times10$ grids, and compared with the graph with MLPs (orange).}
\label{fig:zeroshot}
\end{figure*}

\subsection{Extension to larger graphs}\label{subsec:Large graphs}

The local functions identified on a small graph define the model of any larger graph (Fig.~\ref{fig:system}), by assembling them on its nodes and edges. This is of interest for distributed-parameter systems, where the dimension, and thus the cost of training, grows with the size of the domain. If the nodes and the edges of the larger graph obey the same laws, no training is needed and only the normalization of the data changes. If their physical parameters differ while the nonlinearities are the same, the local functions are kept and rescaled by gains, calibrated with a single experiment on the larger graph. Each edge $e$ has a gain $\gamma_e>0$ on its energy, a gain $\rho_e>0$ on its dissipation and a linear term $b_e\in\mathbb{R}^2$ in its energy, which accounts for its stretching at rest, and each node $i$ has a gain $\mu_i>0$ on its kinetic energy, which accounts for its mass, so that the calibrated Hamiltonian is of the form
\begin{align}
\widehat H(x)&=\sum_{e}\Big(\gamma_e\,\psi_{o(e)}(\Delta q_e)+b_e^\top\Delta q_e\Big)+\sum_i\mu_i\,T_n(p_i), \nonumber\\
\widehat r_e&=\rho_e\,r_{o(e)}\big(\Delta q_e,\ \mu_b p_b-\mu_a p_a\big). \label{eq:cal}
\end{align}
These parameters are the only ones fitted, by minimizing (\ref{eq:loss}) with the KANs frozen. The pH structure is preserved, since the calibration only rescales $\widehat H$ and $\widehat r_e$, so that $\widehat J=-\widehat J^\top$ and $\widehat R\succeq0$ hold for any value of the parameters.

\section{NUMERICAL EXAMPLE}\label{sec:example}

\subsection{System model}\label{subsec: Model}

We consider the grid of Fig.~\ref{fig:system}, a spatial discretization of a two-dimensional flexible structure (Section~II-B), with $N^2$ masses equal to $1$ and spaced by $L=1$ at rest, the walls included. This results in the mass-spring-damper system of Section~II-B, with the $2N(N+1)$ edges horizontal, of orientation $o=X$, or vertical, of orientation $o=Y$, and the walls as fixed points. The state $x=(q,p)$ has $n=4N^2$ components, that is 36, 64, 100 and 400 for the four different configurations $N=3,4,5,10$, respectively. The forces $u_i\in\mathbb{R}^2$ are applied to the $4N-4$ masses of the border, which gives $8N-8$ inputs and outputs.

\begin{figure*}[!t]
\centering
\includegraphics[width=\textwidth]{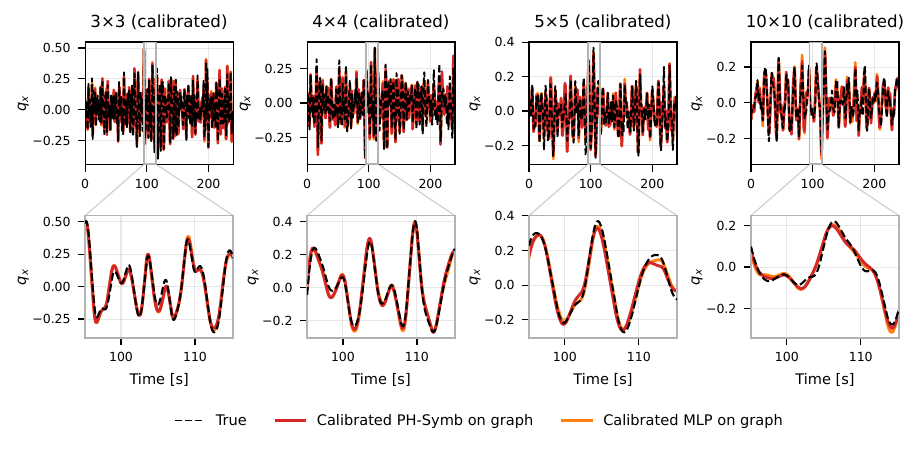}
\caption{Simulated and true displacement $q_x$ of the central mass (Fig.~\ref{fig:system}), which is mass 5, 10, 13 and 55 for $N=3,4,5,10$ for a test experiment (top), and zoom on 20~s (bottom), on the heterogeneous grids with $\delta=0.8$. The model trained on the $3\times3$ grid is calibrated on each grid, and compared with the graph with MLPs (light blue).}
\label{fig:calibration}
\end{figure*}

With $\Delta q_e$ and $\Delta p_e$ defined in (\ref{eq:dq}) and $r_a^0$, $r_b^0$ the positions at rest of the ends of the edge $e=(a,b)$, its current vector, length and direction are
\begin{equation}
d_e=r_b^0-r_a^0+\Delta q_e,\qquad l_e=\|d_e\|,\qquad n_e=\frac{d_e}{l_e},
\end{equation}
so that the spring has the elongation $\varepsilon_e=l_e-L_0$, with the natural length $L_0$. The damper acts on the rate of elongation $\dot\varepsilon_e=n_e^\top\Delta p_e/m$. The spring force $f_e$ and the damping coefficient $w_e$ depend on the orientation as
\begin{alignat}{3}
&o=X:\quad & f_e&=k\varepsilon_e+k_3\varepsilon_e^3,\quad & w_e&=c, \nonumber\\
&o=Y:\quad & f_e&=k\varepsilon_e,\quad & w_e&=c+c_3\dot\varepsilon_e^2, \label{eq:laws}
\end{alignat}
with $k=1.1$, $k_3=5$, $c=0.2$ and $c_3=0.5$. The horizontal edges thus have a cubic spring and a linear damper, and the vertical edges a linear spring and a cubic damper.

The overall model for this grid is then the pH system (\ref{eq:dyn})--(\ref{eq:out}) with
\begin{equation}
\begin{gathered}
J=\begin{bmatrix}0&I\\-I&0\end{bmatrix},\quad R(x)=\begin{bmatrix}0&0\\0&R_p(x)\end{bmatrix},\\[2pt]
H(x)=\sum_i\frac{\|p_i\|^2}{2m}+\sum_e\psi_{o(e)}(\Delta q_e),\quad B=\begin{bmatrix}0\\B_p\end{bmatrix}
\end{gathered}
\end{equation}
where $R_p=\sum_e s_es_e^\top\otimes w_e\,n_en_e^\top$ with $\otimes$ the Kronecker product, $\psi_X=\tfrac12k\varepsilon_e^2+\tfrac14k_3\varepsilon_e^4$ and $\psi_Y=\tfrac12k\varepsilon_e^2$, so that $\partial\psi_o/\partial\varepsilon_e=f_e$, $s_e\in\mathbb{R}^{N^2}$ has the entries $1$ at $b$ and $-1$ at $a$, zero for a wall, and $B_p$ selects the momenta of the masses of $\mathcal{U}$. This is the model of Section~II-B with $J_n=I$, $J_o=0$, $R_i=0$, $r_o=\sqrt{w_e}\,n_e$ in Fig.~\ref{fig:architecture}(2), and $B_n=1$.

The local functions are KANs with cubic splines on 5 grid intervals. The energy $\psi_o$ has widths $(2,2,2,1)$, the dissipation $r_o$ has widths $(4,4,3,2)$, $J_o$ has one layer $(2,8)$, and $T_n$ and $r_n$ have the single layers $(2,1)$ and $(2,2)$. For the graph with MLPs, each KAN is replaced by an MLP of width 16 with SiLU activations, with the layers $(2,16,16,1)$ for $\psi_o$ and $(4,16,16,2)$ for $r_o$, and of width 8 for the other functions. Both models are trained with Adam on the same data, with the two-stage procedure of Section~\ref{subsec: Training}.

\subsection{Homogeneous grids: identification and extension}\label{subsec:ident_exten}

We first consider homogeneous grids, in which all the masses are equal ($m=1$) and all the edges of the same orientation have the same parameters, as in (\ref{eq:laws}). The local functions $\psi_o$, $r_o$ and $T_n$ are then the same on every grid, so that the model identified on the $3\times3$ grid can be used on the larger grids without any data from them and without retraining. This is what we call zero-shot transfer learning.

The model is identified from a training set
 of $N_e=24$ experiments on the $3\times3$ grid. In experiment $r=1,\dots,N_e$, the system is simulated over $T=120$~s from an initial state $x^{(r)}(0)$ sampled uniformly in $[-0.12,0.12]^{n}$, with a random-phase multisine input \cite{pintelon2012}
\begin{equation}
u_c^{(r)}(t)=a_r\sum_{j=6}^{96}A_j\sin\Big(\frac{2\pi jt}{T}+\phi_{cj}^{(r)}\Big),
\end{equation}
for $c=1,\dots,8N-8$, with frequencies $j/T$ between $0.05$ and $0.8$~Hz, phases $\phi_{cj}^{(r)}$ drawn independently and uniformly in $[0,2\pi)$, amplitudes $A_j$ proportional to $j$ and such that $\sum_jA_j^2/2=1$, and a level $a_r\in\{0.6,0.8,1,1.25\}$ shared equally among the experiments. The states, inputs and outputs are sampled with the period $\Delta t=0.02$~s, which gives $x_k^{(r)}$, $u_k^{(r)}$ and $y_k^{(r)}$ for $k=0,\dots,N_r$, $N_r=T/\Delta t$, without noise. 
\begin{table}[h]
\caption{True and identified components of the $3\times3$ grid.}
\label{tab:identified}
\centering
\footnotesize
\renewcommand{\arraystretch}{1.15}
\begin{tabular}{lcc}
\toprule
$\mathbf{Component}$ & $\mathbf{True}$ & $\mathbf{Identified}$ \\
\midrule
$\psi_X$ $(k,k_3,L_0)$ & $1.1,\ 5,\ 0.82$ & $1.07,\ 5.16,\ 0.83$ \\
$\psi_Y$ $(k,k_3,L_0)$ & $1.1,\ 0,\ 0.82$ & $0.88,\ -0.22,\ 0.88$ \\
$w_X$ & $0.2$ & $0.19$ \\
$w_Y$ & $0.2+0.5\,\dot\varepsilon^2$ & $0.28+0.37\,\dot\varepsilon^2$ \\
$T_n$ $(1/m)$ & $1$ & $1.004$ \\
$J_n,\ B_n$ & $I,\ 1$ & $\mathrm{diag}(1.00,\,0.99),\ 1.00$ \\
\bottomrule
\end{tabular}
\end{table}
The derivatives $\zeta_k^{(r)}\simeq\dot x^{(r)}(k\Delta t)$ are estimated along each experiment with a Savitzky--Golay filter. 
Table~\ref{tab:identified} compares the sparse identified components with the true ones, in the original coordinates, after removing the library terms whose coefficients are below 2\,\% of the largest coefficient. As shown in the table, all system parameters are recovered either exactly or approximately.

The identified model is then assembled on the $4\times4$, $5\times5$ and $10\times10$ grids, which have the same laws, without any training. On each grid, it is tested on a test set of 40 experiments of $T=240$~s, twice the duration of the training ones. The error of experiment $r$ is the NRMSE on $q$
\begin{equation}
e^{(r)}=\frac1{n_q}\sum_{j=1}^{n_q}\frac{\Big(\frac1{N_r+1}\sum_{k=0}^{N_r}\big(x^{(r)}_{k,j}-\widehat x^{(r)}_{k,j}\big)^2\Big)^{1/2}}{\sigma_j^{(r)}},
\end{equation}

\begin{table}[t]
 \caption{Median NRMSE on $q$ and computation times of PH-Symb and MLPs on graphs.}
\label{tab:calibration}
\centering
\footnotesize
\renewcommand{\arraystretch}{1.1}
\begin{tabular}{lcccc}
\toprule
 & $\boldsymbol{3\times3}$ & $\boldsymbol{4\times4}$ & $\boldsymbol{5\times5}$ & $\boldsymbol{10\times10}$ \\
\midrule
\multicolumn{5}{l}{\textit{NRMSE, homogeneous grids (zero-shot)}} \\
\cmidrule{1-5}
\quad PH-Symb & 0.15 & 0.18 & 0.21 & 0.25 \\
\quad MLP & 0.06 & 0.11 & 0.13 & 0.24 \\
\midrule
\multicolumn{5}{l}{\textit{NRMSE, heterogeneous grids (calibrated)}} \\
\cmidrule{1-5}
\quad PH-Symb & 0.36 & 0.27 & 0.35 & 0.40 \\
\quad MLP & 0.36 & 0.27 & 0.37 & 0.43 \\
\midrule
\multicolumn{5}{l}{\textit{Calibration time (s)}} \\
\cmidrule{1-5}
\quad PH-Symb & 23 & 40 & 57 & 226 \\
\quad MLP & 20 & 31 & 48 & 238 \\
\midrule
\multicolumn{5}{l}{\textit{Training time on the $3\times3$ grid (min)}} \\
\cmidrule{1-5}
\quad PH-Symb & \multicolumn{4}{c}{20} \\
\quad MLP & \multicolumn{4}{c}{20} \\
\bottomrule
\end{tabular}
\end{table}

where $n_q=2N^2$ is the number of components of $q$, $\widehat x$ is the predicted state and $\sigma_j^{(r)}$ is the standard deviation of $x^{(r)}_{k,j}$ over $k$. The median of $e^{(r)}$ over the 40 experiments is given in the first block of Table~\ref{tab:calibration}. It increases slowly with the size of the grid, and Fig.~\ref{fig:zeroshot} shows the displacement of the central mass (Fig.~\ref{fig:system}), which has no input, for one experiment. The local functions of the graph, which describe the constitutive laws of the edges and of the nodes, can also be approximated by MLPs instead of KANs, within the same architecture. As a reference for accuracy, we compare with this model, which is assembled, trained on the same data for about the same time (Table~\ref{tab:calibration}, last block) and transferred in the same way. Thanks to the graph architecture, PH-Symb identified on the $3\times3$ grid transfers without any retraining to the larger grids, with an error that grows only from 0.15 to 0.25 on the $10\times10$ grid while the dimension of the state increases from 36 to 400. The MLPs reach slightly lower errors, but at the cost of interpretability, since the model of PH-Symb is symbolic (Table~\ref{tab:identified}) and that of the MLPs is not. 
To measure what the graph structure brings, we compare with classic methods that learn the pH components as functions of the whole state, without the graph: PH-Symb \cite{elmessaoudi2026phsymb}, ISO-pHNN \cite{cherifi2025} and pseudo-Hamiltonian neural networks \cite{eidnes2023}. We restrict this comparison to the $3\times3$ grid, since their training time grows with the number of states and quickly becomes impractical. On this grid, they need about five times more training time than PH-Symb on the graph, which takes 20 min, to reach an NRMSE of the same order of magnitude. PH-Symb on the graph can therefore be identified faster on a small grid, and applied without additional data and training to larger grids when the parameters are the same.

\subsection{Heterogeneous grids: extension with calibration}

We now let the parameters vary from one edge and one node to another, the nonlinearities being unchanged. The orientations and the laws (\ref{eq:laws}) are those of Section~\ref{subsec: Model}, but each coefficient $k$, $k_3$, $c$, $c_3$ of each edge and the mass $m$ of each node is multiplied by $1+\delta u$, where $u$ is sampled uniformly in $[-1,1]$ for each edge and each node, around the base values $k=1.6$, $k_3=3$, $c=0.35$, $c_3=0.9$ and $m=1.3$. The coefficients that are zero stay zero. The model identified on the $3\times3$ grid is then assembled on the $3\times3$, $4\times4$, $5\times5$ and $10\times10$ grids with these parameters, and calibrated as in Section~\ref{subsec:Large graphs} on a single experiment of $T=120$~s generated as in Section~\ref{subsec:ident_exten}. The calibration fits the gains $\gamma_e$, $\rho_e$, $b_e$ and $\mu_i$ of (\ref{eq:cal}), that is $4|\mathcal{E}|+N^2$ parameters, namely 105, 176, 265 and 980 for the four grids.

Fig.~\ref{fig:calibration} shows the simulated trajectories over 240~s for $\delta=0.8$, so that the coefficients vary by $\pm80\,\%$ around their base values. The calibrated model follows the true trajectories on the four grids. The errors of the second block of Table~\ref{tab:calibration} are larger than in the homogeneous case, but they remain of the same order for the KANs and the MLPs. The calibration times of the third block grow with the size of the graph, yet stay below 4~min, which is short compared with the training on the $3\times3$ grid (last block), done only once.

\subsection{Robustness to noise}

\begin{figure}[t]
\centering
\includegraphics{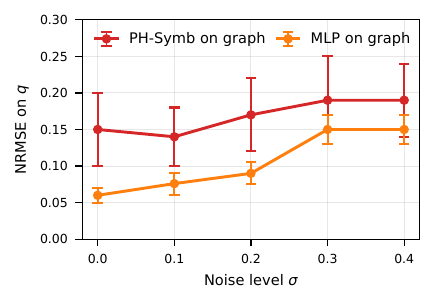}
\caption{Median NRMSE on $q$ (line) and standard deviation (bars) over 5 seeds, versus the noise level $\sigma$, for the model trained and tested on the $3\times3$ grid.} 
\label{fig:noise}
\end{figure}

We finally test the robustness of the identification to measurement noise on the $3\times3$ grid, for both models. A Gaussian noise of standard deviation $\sigma$ times the standard deviation of the channel is added to the training and validation states, with $\sigma\in\{0,0.1,0.2,0.3,0.4\}$. The window of the Savitzky--Golay filter is chosen for each $\sigma$ from a sweep of the derivative error, namely with (length, order) of $(31,3)$ for $\sigma=0$, $(71,5)$ for $0.1$ and $0.2$, and $(101,5)$ for $0.3$ and $0.4$. Each model is trained with 10 seeds per noise level, and tested on the 40 noise-free experiments of $T=240$~s. Fig.~\ref{fig:noise} shows the median and the standard deviation of the NRMSE on $q$. The error of both models increases slightly with the noise level but not much, even for $\sigma=0.4$, which shows that the approach is robust to noise.

\section{CONCLUSION}\label{sec:conclusion}
This paper has extended PH-Symb to high-dimensional nonlinear pH systems on graphs, with local KANs shared by the nodes and the edges of the same type. The model identified on a small grid of masses, springs and dampers is symbolic, and is extended to larger grids without retraining when the local laws are the same, or after a short calibration when the coefficients of the nonlinearities differ. Future work will consider energies defined on hyperedges, which involve more than two nodes, to cover beams and plates.
\bibliographystyle{IEEEtran}
\bibliography{refs}

\end{document}